\documentclass[a4paper]{amsart}

\usepackage{amssymb}
\usepackage{enumerate}
\usepackage{mathtools}
\usepackage{booktabs}
\usepackage{tikz-cd}
\usepackage{hyperref}
\theoremstyle{plain}
\newtheorem{theorem}{Theorem}[section]
\newtheorem{lemma}[theorem]{Lemma}

\newtheorem{corollary}[theorem]{Corollary}

\theoremstyle{definition}

\theoremstyle{remark}
\newtheorem{remark}[theorem]{Remark}

\numberwithin{equation}{section}
\newcommand{\R}{\mathbb{R}}

\newcommand{\Scal}{\operatorname{Scal}}
\newcommand{\ch}{\operatorname{ch}}
\newcommand{\ind}{\operatorname{ind}}

\newcommand{\ad}{\operatorname{ad}}
\newcommand{\tr}{\operatorname{tr}}

\begin{document}

\title[scalar curvature rigidity]{scalar curvature rigidity of bi-invariant metrics on compact semisimple Lie groups}

\author{Chengzhang Sun}
\address{Beijing International Center for Mathematical Research, Peking University, Beijing, 100871, P. R. China}
\email{chengzhang@bicmr.pku.edu.cn}

\author{Yukai Sun}
\address{School of Mathematics and Statistics, Henan University, Kaifeng 475004, P. R. China, and Center for Applied Mathematics of Henan Province, Henan University, Zhengzhou 450046, P. R. China}
\email{sunyukai@henu.edu.cn}

\date{}


\begin{abstract}
    Let \(G\) be a compact connected semisimple Lie group with a bi-invariant metric, and let \(M\) be a closed connected spin manifold of the same dimension as \(G\). We prove that any smooth area-nonincreasing map \(f\colon M\to G\) of nonzero degree is a local isometry if the scalar curvature of \(M\) is at least that of \(G\). Suspending the fundamental-representation classes in odd \(K\)-theory gives a twisted Dirac operator of nonzero chiral index on the product of \(M\) with a torus. A sharp Casimir estimate forces this operator to be invertible for a sufficiently large torus unless \(f\) is a local isometry.
\end{abstract}

\maketitle

\section{Introduction}

Gromov asked whether bi-invariant metrics on compact Lie groups are extremal for scalar curvature in his sense, singling out \(\mathrm{SO}(5)\) in his \emph{Four Lectures on Scalar Curvature} \cite[pp.~26--27]{GromovFourLectures}. The usual index argument faces an obstacle: a positive-dimensional Lie group has a trivial tangent bundle, so the Euler class of the tangent bundle vanishes and the Euler-class argument cannot produce a nonzero index \cite[p.~48]{Gromov101}. Llarull's rigidity theorem \cite[Theorem~C]{Llarull} gives the comparison for \(\mathrm{SU}(2)\), and passage to a finite cover gives \(\mathrm{SO}(3)\). Lockman and Zeidler \cite[Corollary~B]{LockmanZeidler} cover products of round \(3\)-spheres of arbitrary radii as a special case of their theorem for products of strictly convex hypersurfaces. This gives the comparison for products of \(\mathrm{SU}(2)\) with bi-invariant metrics; by the covering reduction in Section~\ref{sec:proof}, the same holds for their finite central quotients. Goette and Semmelmann \cite[Theorems~2.4 and~2.7]{GoetteSemmelmann} proved comparison results for Riemannian manifolds with nonnegative curvature operator and nonzero Euler characteristic, and treated metric comparison on odd compact symmetric spaces of rank difference one.\footnote{Goette later identified a gap in the stabilization argument in dimensions congruent to three modulo four \cite[Example~2.3]{Goette}.} The symmetric space presentation \((G\times G)/\operatorname{diag}G\) has rank difference \(\operatorname{rank}G\), so the rank-difference-one results do not cover groups of higher rank. Y.~Sun and Dai \cite[Theorem~1]{SunDai} proved rigidity for bi-invariant metrics on compact connected semisimple groups among left-invariant competitors that dominate the reference metric on tangent vectors; their theorem also treats normal homogeneous metrics on quotients.

The following theorem answers Gromov's question for compact connected semisimple groups, including \(\mathrm{SO}(5)\). It assumes that \(\mathrm{d}f\) is area-nonincreasing and that the domain is spin.

\begin{theorem}\label{thm:main}
    Let \((G^n,g_0)\) be a compact connected semisimple Lie group with a bi-invariant metric, and let \((M^n,g)\) be a closed connected spin Riemannian manifold. Suppose that \(f\colon M\to G\) is a smooth map of nonzero degree and that
    \begin{equation}\label{eq:hypotheses}
        \|\Lambda^2 \mathrm{d}f\|_{\mathrm{op}}\le 1,
        \qquad
        \Scal_g\ge \Scal_{g_0}\circ f.
    \end{equation}
    Then \(f\) is a local isometry. If \(G\) is simply connected, \(f\) is an isometry.
\end{theorem}

\begin{corollary}\label{cor:area-rigid}
    Every bi-invariant metric \(g_0\) on a compact connected semisimple Lie group \(G\) is area-rigid. In particular, if a smooth metric \(g\) on \(G\) dominates \(g_0\) as a metric on \(\Lambda^2 TG\) and \(\Scal_g\ge\Scal_{g_0}\), then \(g=g_0\).
\end{corollary}

The proof has four steps. First, we use the clutching construction on a torus \(T^r\) to construct a twisting bundle \(\mathcal{E}\) from the fundamental representations of \(G\); Hodgkin's theorem \cite[Theorem~A]{Hodgkin} ensures that the product of the classes of the fundamental representations is nonzero. The chiral Dirac operator on \(M\times T^r\) twisted by the pullback of \(\mathcal{E}\) has nonzero index (Section~\ref{sec:twisting}). Second, we prove a sharp Casimir bound for the interpolated operators, with the constants \(c_k\) supplied by the Freudenthal--de Vries strange formula \cite[\S47.11]{FreudenthalDeVries} (Section~\ref{sec:casimir}). Third, we estimate the Clifford square of the Lie bracket and the twisting curvature; the resulting deficit is a nonnegative potential \(q\) that vanishes only where \(\mathrm{d}f\) is isometric (Section~\ref{sec:bracket}). Fourth, we convert a nontrivial nonnegative potential into a uniform lower bound for the twisted Dirac operator on \(M\times T^r\), contradicting the nonzero index for a sufficiently large torus (Section~\ref{sec:lower-bound}). Section~\ref{sec:proof} reduces the general case to the simply connected one and completes the proof of Theorem~\ref{thm:main} and Corollary~\ref{cor:area-rigid}.

\subsection*{Acknowledgements}
Y. S. is partially supported by the National Natural Science Foundation of China (No. 12601093).

\subsection*{Declaration of generative AI use}
The results were obtained with the help of OpenAI's ChatGPT 6.2 Sol. Its main contribution is finding the \(K\)-theoretic class that produces the nontrivial index and a manageable curvature term. It also prepares an earlier draft of this manuscript and, with DeepSeek-V4.1-flash, polishes the language. All mathematical results and proofs are checked by the authors, who take full responsibility for the content of the article.

\section{The twisting bundle and the Dirac index}\label{sec:twisting}

From Sections~\ref{sec:twisting} to Section~\ref{sec:lower-bound}, assume that \((G^n,g_0)\) is positive-dimensional, simply connected, and satisfies the assumptions in Theorem~\ref{thm:main}. This section constructs the twisting bundle \(\mathcal{E}\) on \(G\times T^r\) and shows that the twisted Dirac operator on \(M\times T^r\) has nonzero index.

\subsection{Normalization and the product manifold}

Let \(G\) be a compact connected semisimple Lie group, simply connected until Section~\ref{sec:proof}. We use the standard structure theory of compact semisimple Lie groups; see \cite{FreudenthalDeVries}. Its Lie algebra splits into simple ideals
\[
    \mathfrak{g}=\bigoplus_k\mathfrak{g}_k,
\]
and we write \(n_k=\dim\mathfrak{g}_k\) and \(G=\prod_k G_k\), with \(G_k\) the compact simply connected simple group with Lie algebra \(\mathfrak{g}_k\). Let \(B\) be the Killing form and \(B_k=B|_{\mathfrak{g}_k}\). A bi-invariant metric \(g_0\) restricts on \(\mathfrak{g}_k\) to
\begin{equation}\label{eq:metric-normalization}
    g_0|_{\mathfrak{g}_k}=-s_kB_k,\qquad s_k>0,
\end{equation}
and distinct simple ideals are orthogonal. We fix \(g_0\)-orthonormal bases
\begin{equation}\label{eq:basis}
    (E_{k,a})_{a=1}^{n_k}\subset\mathfrak{g}_k.
\end{equation}
This basis is fixed once and for all. We set
\begin{equation}\label{eq:c_k}
    c_k=\frac{n_k}{8s_k}.
\end{equation}
The constants \(c_k\) are the sharp Casimir bounds of Section~\ref{sec:casimir} and will be used throughout the paper. Let \(\operatorname{pr}_k\colon\mathfrak{g}\to\mathfrak{g}_k\) be the orthogonal projection. Since \(g_0\) is bi-invariant, its inner product \(\langle\cdot,\cdot\rangle_0\) satisfies
\begin{equation}\label{eq:ad-invariance}
    \langle[X,Y],W\rangle_0=\langle X,[Y,W]\rangle_0,\qquad X,Y,W\in\mathfrak{g}.
\end{equation}
We shall use this identity repeatedly.

Put \(r=\operatorname{rank}G\). Extend the unitary fundamental representations of the factors \(G_k\) trivially over the other factors and enumerate them as
\[
    \rho_i\colon G\longrightarrow \mathrm{U}(V_i),\qquad 1\le i\le r.
\]
Here \(V_i\) is a finite-dimensional complex Hermitian vector space, and ``fundamental'' means that the highest weight of \(\rho_i\) is one of the fundamental weights \(\varpi_i\), cf.~Section~\ref{sec:casimir}. Every simple factor of rank \(r_k\) contributes \(r_k\) such representations, and \(\sum_k r_k=r\).

For a closed connected spin Riemannian \(n\)-manifold \((M,g)\), define
\begin{equation}\label{eq:g_L}
    Z=M\times T^r,\qquad
    g_L=g\oplus L^2\sum_{i=1}^r \mathrm{d}t_i^2,\qquad L>0,
\end{equation}
with the product spin structure and circles of period one. Thus \(t_i\in\R/\mathbb{Z}\), the \(i\)-th circle has length \(L\), and \(L\) is the stabilization parameter. This torus stabilization is a multiparameter analogue of the large-circle stabilization in \cite{Llarull}. The metric \(g_L\) will be used throughout Sections~\ref{sec:bracket} and~\ref{sec:lower-bound}. Since \(n-r=2|\Phi^+|\), cf.~Section~\ref{sec:weight}, the dimension \(\dim Z=n+r\) is even.

We use the standard twisted Dirac operator on \((Z,g_L)\); see \cite{LawsonMichelsohn} for background. The spinor bundle of \(Z\) splits as \(S=S^+\oplus S^-\). For a Hermitian bundle \(\mathcal{F}\) with unitary connection, the twisted Dirac operator \(D\) exchanges the two halves; we write \(D^\pm\colon\Gamma(S^\pm\otimes\mathcal{F})\to\Gamma(S^\mp\otimes\mathcal{F})\) for its chiral parts. The Lichnerowicz formula reads
\begin{equation}\label{eq:lichnerowicz}
    D^2=\nabla^*\nabla+\frac{\Scal}{4}\,\mathrm{Id}+\mathcal{R},
\end{equation}
where \(\mathcal{R}\) is the twisting curvature endomorphism. In Section~\ref{sec:bracket} we apply \eqref{eq:lichnerowicz} to the twisting bundle \(\mathcal{E}\) and write \(\mathcal{R}=\mathcal{R}_L\).

\subsection{Unitary \texorpdfstring{\(K\)}{K}-theory and the fundamental-representation classes}

We briefly recall the \(K\)-theory language of \cite{Hodgkin}. For any compact manifold \(G\), \(K^0(G)\) is the Grothendieck group of complex vector bundles: formal differences \([\mathcal{F}_1]-[\mathcal{F}_2]\) of isomorphism classes, subject to \([\mathcal{F}_1\oplus\mathcal{F}_2]=[\mathcal{F}_1]+[\mathcal{F}_2]\), with ring product induced by \(\otimes\). The odd group \(K^1(G)\) can be described as homotopy classes of maps \(G\to \mathrm{U}(N)\) for \(N\) large; a unitary representation \(\rho_i\colon G\to \mathrm{U}(V_i)\) therefore defines a canonical class
\[
    \beta_i=[\rho_i]\in K^1(G).
\]
Tensor product makes \(K^*(G)=K^0(G)\oplus K^1(G)\) a \(\mathbb{Z}/2\)-graded ring. Hodgkin's theorem \cite[Theorem~A]{Hodgkin} states that for compact connected simply connected semisimple \(G\) of rank \(r\), the ring \(K^*(G)\) is an exterior algebra over \(\mathbb{Z}\) on the \(r\) odd generators \(\beta_1,\dots,\beta_r\):
\[
    K^*(G)\cong\Lambda_{\mathbb{Z}}(\beta_1,\dots,\beta_r).
\]
In particular, the product \(\beta_1\cdots\beta_r\ne 0\).

The Chern character relates these classes to differential forms. On \(K^0\), it is the usual \(\ch(\mathcal{F})=\tr\exp\bigl(\tfrac{\imath}{2\pi}F^{\mathcal{F}}\bigr)\) at the level of connections, where \(\imath^2=-1\); on \(K^1\), there is an \emph{odd Chern character}
\[
    \ch_{\mathrm{odd}}\colon K^1(G)\longrightarrow H^{\mathrm{odd}}(G;\mathbb{Q}).
\]
For a CW pair \((X,A)\), a class in \(K^0(X,A)\) can be represented by two bundles over \(X\) together with an isomorphism of their restrictions to \(A\). Then \(\ch_{\mathrm{odd}}\) is characterized by the commutative diagram:
\[
    \begin{tikzcd}
        K^1(G) \rar\dar{\ch_{\mathrm{odd}}} & K^0(G\times S^1,G\times\{0\}) \dar{\ch} \\
        H^{\mathrm{odd}}(G;\mathbb{Q}) \rar & H^{\mathrm{even}}(G\times S^1,G\times\{0\})
    \end{tikzcd}
\]
The upper horizontal arrow is the clutching isomorphism described in Section~\ref{sec:clutching}, and the lower one is cohomological suspension.

The Atiyah--Hirzebruch theorem \cite{AtiyahHirzebruch} states that the total Chern character is a ring isomorphism after tensoring with \(\mathbb{Q}\):
\[
    \ch\colon K^*(G)\otimes\mathbb{Q}\xrightarrow{\ \cong\ }H^*(G;\mathbb{Q}).
\]
Set \(\gamma_i=\ch_{\mathrm{odd}}(\beta_i)\). Write \(\Xi=\gamma_1\cdots\gamma_r\). Since the total Chern character sends \(\beta_i\) to \(\gamma_i\), the Chern character isomorphism gives \(\Xi\ne0\). Since the \(\gamma_i\) generate \(H^*(G;\mathbb{Q})\) and \(\gamma_i^2=0\), the class \(\Xi\) annihilates every positive-degree class. If a homogeneous component \(\Xi_d\in H^d(G;\mathbb{Q})\) with \(d<n\) were nonzero, Poincaré duality would give \(a\in H^{n-d}(G;\mathbb{Q})\) with \(\langle\Xi_d a,[G]\rangle\ne0\). But \(\Xi_d a\) is the degree-\(n\) component of \(\Xi a=0\). Hence \(\Xi\in H^n(G;\mathbb{Q})\).

\subsection{The clutching construction}\label{sec:clutching}

There is a natural isomorphism
\[
    K^1(G)\cong K^0(G\times S^1,G\times\{0\}).
\]
An odd class is represented by a bundle via \emph{clutching} on a circle, similar to \cite[Definition~2.4 and Lemma~3.1]{LockmanZeidler}. We describe the construction in our setting.

Let \(\theta\in\Omega^1(G;\mathfrak{g})\) be the left Maurer--Cartan form, \(\theta_x=(\mathrm{d}L_{x^{-1}})_x\), characterized by the Maurer--Cartan equation \(\mathrm{d}\theta+\tfrac12[\theta,\theta]=0\). Write
\[
    \omega_i=\mathrm{d}\rho_i(\theta)=\rho_i^{-1}\mathrm{d}\rho_i\in\Omega^1(G;\mathfrak{u}(V_i)),
\]
where \(\mathrm{d}\rho_i\colon\mathfrak{g}\to\mathfrak{u}(V_i)\) is the induced Lie algebra representation; \(\omega_i\) is the pullback of the Maurer--Cartan form of \(\mathrm{U}(V_i)\) and is a flat connection form on the trivial bundle \(G\times V_i\).

Define \(\mathcal{E}_i\) over \(G\times S^1\) by gluing the ends of the trivial \(V_i\)-bundle over \(G\times[0,1]\):
\begin{equation}\label{eq:clutching}
    (x,1,v)\sim\bigl(x,0,\rho_i(x)v\bigr).
\end{equation}
In general, this can be done for any unitary representation \(\rho:G\to \mathrm{U}(V)\), producing a bundle \(\mathcal{E}\); the map \([\rho]\mapsto [\mathcal{E}]-[V]\), with the restrictions identified by the trivialization over \(G\times\{0\}\) from the clutching construction, is the isomorphism stated at the beginning of this subsection.

\begin{lemma}[Chern character of \(\mathcal{E}_i\)]
    The Chern character of \(\mathcal{E}_i\) is given by
    \[
        \ch(\mathcal{E}_i)=\dim V_i+\gamma_i u_i,
    \]
    where \(u_i\) is a generator of \(H^1(S^1;\mathbb{Z})\) pulled back to \(G\times S^1\).
\end{lemma}
The generators are chosen so that the above formula has a plus sign. We orient each circle by \(u_i\) and use the product orientations on \(T^r\) and \(Z\).
\begin{proof}
    Since \(\gamma_i=\ch_{\mathrm{odd}}([\rho_i])\), and since the ordinary Chern character of \([\mathcal{E}_i]-[V_i]\) is \(\ch(\mathcal{E}_i)-\dim V_i\), the commutative diagram above shows that they are related by the suspension in the ordinary cohomology: \(\gamma\mapsto\gamma\smile u_i\).
\end{proof}

To put a connection on \(\mathcal{E}_i\), choose a smooth function \(\eta\colon[0,1]\to[0,1]\) equal to \(0\) near \(0\), and equal to \(1\) near \(1\); take
\[
    \nabla^{\mathcal{E}_i}=\mathrm{d}+\eta(t_i)\,\omega_i
\]
on the trivial \(V_i\)-bundle over \(G\times[0,1]\), where \(t_i\) is the coordinate on \([0,1]\). It is flat near \(G\times\{0,1\}\): the zero connection near \(t_i=0\), the flat connection \(\omega_i\) near \(t_i=1\). They differ by a gauge transform under the gluing map \(\rho_i\); therefore the connection \(\nabla^{\mathcal{E}_i}\) indeed descends smoothly to \(\mathcal{E}_i\). The interpolation between gauge-equivalent flat connections is the mechanism used in the spectral-flow arguments of \cite[\S3]{LiSuWang} and \cite[\S4]{BarZiemke}. Its curvature will be analyzed in Section~\ref{sec:bracket}.

Finally, on \(G\times T^r\) set
\begin{equation}\label{eq:bundle-E}
    \mathcal{E}=\bigotimes_{i=1}^r \operatorname{pr}_i^*\mathcal{E}_i,
\end{equation}
where \(\operatorname{pr}_i\colon G\times T^r\to G\times S^1\) retains \(G\) and the \(i\)-th circle. This is the twisting bundle used throughout the paper. Each factor carries the pulled-back connection, and \(\mathcal{E}\) carries the tensor product connection.

\subsection{The nonzero index lemma}

For a map \(f\colon M\to G\), write \(\mathcal{E}_f=(f\times\mathrm{id})^*\mathcal{E}\); we write \(D_L\) for the Dirac operator on \((Z,g_L)\) twisted by \(\mathcal{E}_f\) and \(D_L^\pm\) for its chiral parts.

\begin{lemma}[Nonzero index]\label{lem:nonzero-index}
    The Hermitian bundle \(\mathcal{E}\) with connection on \(G\times T^r\), explicitly defined in Section~\ref{sec:clutching}, satisfies the following property: For any smooth map of nonzero degree \(f\colon M\to G\) from a closed connected spin \(n\)-manifold, the chiral Dirac operator \(D_L^+\) of \((Z,g_L)\) twisted by \(\mathcal{E}_f=(f\times\mathrm{id})^*\mathcal{E}\) has nonzero index for every \(L>0\).
\end{lemma}

\begin{proof}
    We use the notations as in Section~\ref{sec:clutching}: \(\beta_i=[\rho_i]\in K^1(G)\) are generators of \(K^*(G)\), \(\gamma_i=\ch_{\mathrm{odd}}(\beta_i)\). The product \(\gamma_1\cdots\gamma_r\ne 0\) in the top cohomology. Hence,
    \begin{equation}\label{eq:top-product}
        \int_G\gamma_1\cdots\gamma_r\neq 0.
    \end{equation}

    Let \(\mathcal{E}=\bigotimes_i \operatorname{pr}_i^*\mathcal{E}_i\) be the bundle with connection on \(G\times T^r\) constructed in Section~\ref{sec:twisting}, so that \(\ch(\mathcal{E}_i)=\dim V_i+\gamma_i u_i\). Let \(D_L\) be the Dirac operator of \((Z,g_L)\) twisted by \(\mathcal{E}_f\) with the pulled-back connection. The Atiyah--Singer index theorem \cite{AtiyahSinger} gives
    \[
        \ind D_L^+
        =\Bigl\langle\widehat{A}(Z)\,\ch(\mathcal{E}_f),[Z]\Bigr\rangle.
    \]
    Note that \(\widehat{A}(Z)\) is pulled back from \(M\), since \(T^r\) is parallelizable with trivial Pontryagin classes. Moreover,
    \[
        \ch(\mathcal{E}_f)=\prod_{i=1}^r\bigl(\dim V_i+f^*\gamma_i\,u_i\bigr).
    \]
    The only term that survives integration over \(T^r\) is \((-1)^{r(r-1)/2}f^*(\gamma_1\cdots\gamma_r)\,u_1\cdots u_r\), of total degree \(n+r=\dim Z\), and \(\widehat{A}(Z)\) contributes only its degree-zero term \(1\) against it. The sign comes from moving each \(u_i\) past the later odd classes. Thus, for every \(L>0\),
    \begin{equation}\label{eq:index}
        \ind D_L^+=(-1)^{r(r-1)/2}\deg(f)\int_G\gamma_1\cdots\gamma_r\neq 0.
        \qedhere
    \end{equation}
\end{proof}

\begin{remark}
    The index \eqref{eq:index} is independent of \(L\) and nonzero for every map of nonzero degree. In Sections~\ref{sec:casimir}--\ref{sec:lower-bound} we show that if \(f\) satisfies \eqref{eq:hypotheses} but \(\mathrm{d}f\) fails to be an isometry at some point, then \(D_L\) has no kernel for large \(L\), so \(\ind D_L^+=0\), a contradiction. This replaces the Euler-class argument, which does not apply because \(TG\) is trivial.
\end{remark}

\section{The Casimir estimate}\label{sec:casimir}

This section proves the sharp operator bound that will control the twisting curvature in Section~\ref{sec:bracket}. The main ingredients are elementary representation theory of compact semisimple Lie algebras and the Freudenthal--de Vries strange formula. We first recall the notions of weights and the Casimir element, then define the interpolated operators, and finally prove the bound.

\subsection{Weights and the Casimir element}\label{sec:weight}

We recall the standard facts on root systems, weights, and the Casimir element; see \cite{FreudenthalDeVries} for details. Fix a simple ideal \(\mathfrak{g}_k\) and a maximal torus \(\mathfrak{t}_k\subset\mathfrak{g}_k\), with complexification \(\mathfrak{h}_k=\mathfrak{t}_k\otimes\mathbb{C}\). In this subsection we suppress \(k\) and write \(r=\operatorname{rank}G_k\) and \(n=\dim\mathfrak{g}_k\). Let \(\Phi\subset\mathfrak{h}^*\) be the root system, so that
\[
    \mathfrak{g}\otimes\mathbb{C}=\mathfrak{h}\oplus\bigoplus_{\alpha\in\Phi}\mathfrak{g}_\alpha,
    \qquad
    \mathfrak{g}_\alpha=\{X\in\mathfrak{g}\otimes\mathbb{C}:[H,X]=\alpha(H)X\text{ for all }H\in\mathfrak{h}\}.
\]
For a representation \(\rho\) and \(\lambda\in\mathfrak{h}^*\), the weight space is
\[
    \mathcal{V}_\lambda=\{v:\rho(H)v=\lambda(H)v\text{ for all }H\in\mathfrak{h}\}.
\]
If \(\mathcal{V}_\lambda\ne0\), then \(\lambda\) is called a \emph{weight} of \(\rho\). The Killing form \(B\) is positive definite on \(\imath\mathfrak{t}\). We use its dual inner product \(\langle\cdot,\cdot\rangle\) on \((\imath\mathfrak{t})^*\), where the roots and weights are real, and extend it complex bilinearly to \(\mathfrak{h}^*\).

Choose positive roots \(\Phi^+\), simple roots \(\alpha_1,\dots,\alpha_r\), and fundamental weights \(\varpi_1,\dots,\varpi_r\), determined by
\[
    \frac{2\langle\varpi_i,\alpha_j\rangle}{\langle\alpha_j,\alpha_j\rangle}=\delta_{ij}.
\]
A weight is dominant integral if it is a nonnegative integer combination of the \(\varpi_i\); we write \(\mu\le\lambda\) if \(\lambda-\mu\) is a nonnegative integer combination of simple roots. By the theorem of the highest weight, the irreducible finite-dimensional representations are \(\mathcal{L}(\lambda)\) for dominant integral \(\lambda\), the highest weight \(\lambda\) occurs once, and every other weight \(\mu\) satisfies \(\mu\le\lambda\). We shall use the standard facts that \(\mathcal{L}(\lambda_1)\otimes\mathcal{L}(\lambda_2)\) has highest weight \(\lambda_1+\lambda_2\) and that every irreducible constituent has highest weight at most \(\lambda_1+\lambda_2\).

Set
\[
    \delta=\frac12\sum_{\alpha\in\Phi^+}\alpha.
\]
Then \(\delta=\sum_i\varpi_i\) is dominant integral; this follows by applying the simple reflections.

\begin{lemma}\label{lem:fundamental pairing}
    The pairing of any two fundamental weights is nonnegative.
\end{lemma}
\begin{proof}
    The Gram matrix \(\mathbf{H}_{ij}:=\langle\alpha_i,\alpha_j\rangle\) of simple roots has nonpositive off-diagonal entries and is positive definite. For \(a>\varrho_{\max}(\mathbf{H})\), its inverse is given by the convergent series
    \[
        \mathbf{H}^{-1}=a^{-1}\sum_{m\ge 0}\bigl(I-\mathbf{H}/a\bigr)^m,
    \]
    which is entrywise nonnegative since every summand is so.

    Write \(\varpi_i=\sum_k p_{ik}\alpha_k\) and \(\mathbf{P}=(p_{ik})\). Then the defining relations of the fundamental weights give
    \[
        \mathbf{P}\mathbf{H}=\mathbf{D}=\operatorname{diag}\bigl(\langle\alpha_i,\alpha_i\rangle/2\bigr).
    \]
    Hence the Gram matrix for weights \(\widehat{\mathbf{H}}_{ij}=\langle\varpi_i,\varpi_j\rangle\) is
    \[
        \widehat{\mathbf{H}}=\mathbf{P}\mathbf{H}\mathbf{P}^{\top}=\mathbf{D}\mathbf{H}^{-1}\mathbf{D},
    \]
    which is entrywise nonnegative.
\end{proof}

The Casimir element is
\[
    \mathrm{Cas}=-\sum_a e_a^2\in\mathcal{U}(\mathfrak{g}),
\]
where \(\mathcal{U}(\mathfrak{g})\) is the universal enveloping algebra of \(\mathfrak{g}\) and \((e_a)\) is a \((-B)\)-orthonormal basis of \(\mathfrak{g}\). It is independent of the basis and central in \(\mathcal{U}(\mathfrak{g})\), so it acts by a scalar on each irreducible representation.

\begin{lemma}\label{lem:casimir eigenvalue}
    On \(\mathcal{L}(\lambda)\), the Casimir element acts as the scalar
    \[
        C(\lambda)=\langle\lambda,\lambda+2\delta\rangle.
    \]
\end{lemma}
We shall refer to \(C(\lambda)\) as the \emph{Casimir eigenvalue}.
\begin{proof}
    Choose a \((-B)\)-orthonormal basis \((T_i)_{i=1}^r\) of \(\mathfrak{t}\) and put \(H_i=\imath T_i\). For each \(\alpha\in\Phi^+\), choose \(e_\alpha\in\mathfrak{g}_\alpha\), \(e_{-\alpha}\in\mathfrak{g}_{-\alpha}\) such that \(B(e_\alpha,e_{-\alpha})=1\). One checks that
    \[
        \mathrm{Cas}=\sum_{i=1}^r H_i^2+\sum_{\alpha\in\Phi^+}(e_\alpha e_{-\alpha}+e_{-\alpha}e_\alpha).
    \]
    On \(\mathcal{L}(\lambda)\), compute the action on an eigenvector \(v\in\mathcal{L}(\lambda)_\lambda\). For the Cartan part,
    \[
        \sum_{i=1}^r H_i^2v=\sum_{i=1}^r \lambda(H_i)^2v=\langle\lambda,\lambda\rangle v.
    \]
    For the root space part, since \(e_\alpha v=0\) for the highest weight \(\lambda\),
    \[
        (e_\alpha e_{-\alpha}+e_{-\alpha}e_\alpha)v=[e_\alpha,e_{-\alpha}]v.
    \]
    The lemma follows from the claim
    \[
        [e_\alpha,e_{-\alpha}]v=\langle\lambda,\alpha\rangle v
    \]
    and the definition of \(\delta\).

    To prove the claim, use the invariance of the Killing form. For any \(H\in\mathfrak{h}\),
    \[
        B([e_\alpha,e_{-\alpha}],H)=B(e_\alpha,[e_{-\alpha},H])=B(e_\alpha,\alpha(H)e_{-\alpha})=\alpha(H).
    \]
    Hence \([e_\alpha,e_{-\alpha}]\in\mathfrak{h}\), and
    \[
        [e_\alpha,e_{-\alpha}]v=\lambda([e_\alpha,e_{-\alpha}])v=\langle\lambda,\alpha\rangle v. \qedhere
    \]
\end{proof}

\begin{corollary}\label{cor:casimir eigenvalue}
    For the weight \(\delta=\frac12\sum_{\alpha\in\Phi^+}\alpha\), the Casimir eigenvalue is
    \[
        C(\delta)=\frac{n}{8}.
    \]
\end{corollary}
\begin{proof}
    The Freudenthal--de Vries \emph{strange formula} \cite[\S47.11]{FreudenthalDeVries} states
    \[
        \|\delta\|^2=\frac{n}{24}.
    \]
    By Lemma~\ref{lem:casimir eigenvalue},
    \[
        C(\delta)=\langle\delta,3\delta\rangle=3\|\delta\|^2=\frac{n}{8}. \qedhere
    \]
\end{proof}

Under the metric normalization \eqref{eq:metric-normalization}, the Casimir element is divided by \(s_k\). Combining \eqref{eq:c_k} and Corollary~\ref{cor:casimir eigenvalue} gives
\begin{equation}\label{eq:C-delta-c_k}
    \frac{C(\delta)}{s_k}=\frac{n_k}{8s_k}=c_k.
\end{equation}
This is the sharp constant in the Casimir bound.

\subsection{Interpolated operators and the Casimir bound}

Recall the orthonormal basis \((E_{k,a})\) from \eqref{eq:basis}. For \(1\le i\le r\), let \(X^{(i)}_{k,a}\) be \(\mathrm{d}\rho_i(E_{k,a})\) acting on the \(i\)-th tensor factor of
\begin{equation}\label{eq:V-tensor}
    V=\bigotimes_{i=1}^r V_i.
\end{equation}
The space \(V\) will be used throughout this section. For \(b=(b_1,\dots,b_r)\in[0,1]^r\), set
\begin{equation}\label{eq:A-def}
    A_{k,a}(b)=\sum_{i=1}^r b_i X^{(i)}_{k,a}\in\mathfrak{u}(V).
\end{equation}
These operators will be used throughout this section and in Section~\ref{sec:bracket}. Each \(A_{k,a}(b)\) is skew-adjoint, being a real combination of skew-adjoint operators acting on different tensor factors. The parameter \(b\) will later be \(b_i=4\eta(t_i)(1-\eta(t_i))\in[0,1]\), so the estimate is needed for all \(b\in[0,1]^r\).

\begin{lemma}[Casimir bound for interpolated operators]\label{lem:casimir}
    For every simple ideal \(\mathfrak{g}_k\) and every \(b\in[0,1]^r\), the operators on \(V\) satisfy
    \begin{equation}\label{eq:casimir-bound}
        -\sum_a A_{k,a}(b)^2\le c_k\,\mathrm{Id}.
    \end{equation}
    Equivalently, for any \(\xi\in V\),
    \[
        \sum_a\|A_{k,a}(b)\xi\|^2\le c_k\|\xi\|^2.
    \]
\end{lemma}

\begin{proof}
    The two inequalities are equivalent because \(A_{k,a}(b)\in\mathfrak{u}(V)\). By \eqref{eq:C-delta-c_k}, the Casimir eigenvalue of \(\mathcal{L}(\delta)\) in the metric normalization is \(c_k\).

    \emph{Step 1: Casimir eigenvalues bound.} For a subset \(J\) of the fundamental representations of this ideal, the highest weight of the tensor product \(\bigotimes_{i\in J}V_i\) is
    \[
        \lambda_J=\sum_{i\in J}\varpi_i.
    \]
    Every irreducible constituent has highest weight \(\mu\le\lambda_J\), cf.~Section~\ref{sec:weight}. Thus, Lemma~\ref{lem:casimir eigenvalue} gives
    \[
        C(\lambda_J)-C(\mu)=\langle\lambda_J-\mu,\ \lambda_J+\mu+2\delta\rangle\ge 0.
    \]
    The inequality follows because \(\lambda_J-\mu\) is a nonnegative combination of simple roots and \(\lambda_J+\mu+2\delta\) is dominant. Also,
    \[
        C(\delta)-C(\lambda_J)=\langle\delta-\lambda_J,\ \lambda_J+3\delta\rangle\ge 0.
    \]
    We used \(\delta-\lambda_J=\sum_{i\notin J}\varpi_i\) and Lemma~\ref{lem:fundamental pairing}. Combining the two comparisons, every constituent of \(\bigotimes_{i\in J}V_i\) has Casimir eigenvalue at most \(C(\lambda_J)\), which does not exceed \(C(\delta)\).

    \emph{Step 2: the operator bound at a vertex of the cube.} At a vertex \(b\in\{0,1\}^r\), the active factors give the subset representation \(A_{k,a}(b)=\mathrm{d}\rho_J(E_{k,a})\), where \(\rho_J=\bigotimes_{i\in J}\rho_i\). The unused factors carry a trivial action. In the metric normalization, the Casimir element is divided by \(s_k\), so Step 1 gives
    \[
        \sum_a\|A_{k,a}(b)\xi\|^2
        =\frac{1}{s_k}\bigl\langle\xi,\,\mathrm{d}\rho_J(\mathrm{Cas})\,\xi\bigr\rangle
        \le\frac{C(\delta)}{s_k}\|\xi\|^2=c_k\|\xi\|^2
    \]
    for all \(b\in\{0,1\}^r\).

    \emph{Step 3: the operator bound for general \(b\).} For fixed \(\xi\in V\), the function
    \[
        b\longmapsto\sum_a\|A_{k,a}(b)\xi\|^2
        =\sum_a\Bigl\|\sum_i b_i\,X^{(i)}_{k,a}\xi\Bigr\|^2
    \]
    is a sum of squared norms of linear functions of \(b\), hence convex on \([0,1]^r\). A convex function on a cube is bounded by its maximum over the vertices, so \(\sum_a\|A_{k,a}(b)\xi\|^2\le c_k\|\xi\|^2\) throughout the cube.
\end{proof}

\begin{remark}
    The constant \(c_k\) is sharp: at \(b=(1,\dots,1)\), let \(J\) be the set of all fundamental representations of \(G_k\). Then \(\lambda_J=\sum_{i\in J}\varpi_i=\delta\), and the tensor product contains the constituent \(\mathcal{L}(\delta)\), whose Casimir eigenvalue for \(g_0\) is \(C(\delta)/s_k=c_k\). The identity \eqref{eq:scalar-identity} relates these constants to the scalar-curvature threshold used in the estimate for the twisting curvature.
\end{remark}

\section{Lie bracket and twisting curvature estimates}\label{sec:bracket}

This section combines the Casimir bound of Section~\ref{sec:casimir} with the geometry of the map \(f\). Lemma~\ref{lem:bracket} is a pointwise Lie-algebraic statement: a Clifford square identity, a sharp bound, and an equality characterization. Lemma~\ref{lem:twisting-curvature} converts it into the lower bound for the twisting curvature endomorphism in the Lichnerowicz formula. We first set up the pulled-back bracket data and recall the Clifford algebra rules.

\subsection{The pulled-back Lie bracket data and Clifford operators}

Given a smooth map \(f\colon M\to G\), at each point of \(M\) choose a \(g\)-orthonormal basis \((e_j)_{j=1}^n\) of \(T_pM\) and put
\[
    v_j=\theta\bigl(\mathrm{d}f(e_j)\bigr)\in\mathfrak{g}.
\]
Thus, \((v_j)\) are the components of \(\mathrm{d}f\) in the left trivialization \(TG\cong G\times \mathfrak{g}\) given by the Maurer--Cartan form; the \(g_0\)-lengths and brackets of the \(v_j\) encode the metric behavior of \(f\) at \(p\). Denote the orthogonal projection to \(\mathfrak{g}_k\) by \(\operatorname{pr}_k\). Since distinct simple ideals commute,
\[
    \operatorname{pr}_k[v_j,v_\ell]=[\operatorname{pr}_k v_j,\operatorname{pr}_k v_\ell],
\]
i.e.\ the projection of a bracket equals the bracket of the projected vectors.

The hypothesis \(\|\Lambda^2 \mathrm{d}f\|_{\mathrm{op}}\le 1\) means that \(\mathrm{d}f\) is \emph{area-nonincreasing}: it does not increase the area of any two-plane:
\[
    |\mathrm{d}f(u)\wedge \mathrm{d}f(v)|_{g_0}\le|u\wedge v|_g\qquad\text{for all }u,v\in T_pM.
\]
In terms of the singular values \(\sigma_1,\dots,\sigma_n\ge 0\) of \(\mathrm{d}f\colon(T_pM,g)\to(\mathfrak{g},\langle\cdot,\cdot\rangle_0)\), this is exactly \(\sigma_j\sigma_\ell\le 1\) for all \(j\neq\ell\). This is weaker than being distance-nonincreasing, \(\|\mathrm{d}f\|_{\mathrm{op}}\le 1\): one singular value may exceed \(1\) if the others compensate.

On the spinors of \((Z,g_L)\), let \(c(e_j)\) be Clifford multiplication, with \(c(e_j)^2=-\mathrm{Id}\). For \(j\neq\ell\), the Clifford relation gives
\[
    \bigl(c(e_j)c(e_\ell)\bigr)^2=-\mathrm{Id},
    \qquad
    \bigl(c(e_j)c(e_\ell)\bigr)^*=-c(e_j)c(e_\ell).
\]
Define the endomorphisms \(\mathcal{T}_{k,a}\) of the spinor bundle \(S\) on \(Z\), and the scalar function \(Q_k\) on \(M\), by
\begin{equation}\label{eq:bracket-defs}
    \mathcal{T}_{k,a}=\frac12\sum_{j<\ell}\bigl\langle[v_j,v_\ell],E_{k,a}\bigr\rangle_0\,
    c(e_j)c(e_\ell),
    \qquad
    Q_k=\frac14\sum_{j<\ell}\bigl\|\operatorname{pr}_k[v_j,v_\ell]\bigr\|_0^2.
\end{equation}
The norm and the inner product are taken with respect to the metric \(g_0\). These notations will be used throughout this section.

Each \(\mathcal{T}_{k,a}\) is skew-adjoint since it is a real combination of the skew-adjoint products \(c(e_j)c(e_\ell)\). The function \(Q_k\) is smooth because the square of the Hilbert--Schmidt norm of a smooth map is smooth; the map here is a smooth bundle map \(\Lambda^2TM\to\mathfrak{g}_k\),
\[
    u\wedge v\mapsto\operatorname{pr}_k[\theta(\mathrm{d}f(u)),\theta(\mathrm{d}f(v))].
\]
Recall \(\|A\|_{\mathrm{HS}}^2=\sum_j\|Ae_j\|^2=\tr(A^*A)\) for a linear map \(A\).

\subsection{The Lie bracket estimate and its equality case}

\begin{lemma}[Lie bracket estimate and equality case]\label{lem:bracket}
    Suppose \(f\colon M\to G\) is smooth and area-nonincreasing. The operators and scalars in \eqref{eq:bracket-defs} satisfy
    \begin{equation}\label{eq:clifford-square}
        -\sum_a \mathcal{T}_{k,a}^2=Q_k\,\mathrm{Id},
    \end{equation}
    \begin{equation}\label{eq:bracket-bound}
        Q_k\le c_k,
    \end{equation}
    and
    \begin{equation}\label{eq:scalar-identity}
        \Scal_{g_0}=2\sum_k c_k.
    \end{equation}
    At a point of \(M\), equality \(Q_k=c_k\) holds for every \(k\) if and only if \(\mathrm{d}f\) is isometric there.
\end{lemma}
Identity \eqref{eq:scalar-identity} will be used repeatedly.

\begin{proof}
    \emph{Step 1: the Clifford square \eqref{eq:clifford-square}.} Expanding \(\mathcal{T}_{k,a}^2\) produces products \(c(e_j)c(e_\ell)\,c(e_p)c(e_q)\) over pairs \(j<\ell\) and \(p<q\), with coefficient
    \[
        \frac14\bigl\langle[v_j,v_\ell],E_{k,a}\bigr\rangle_0
        \bigl\langle[v_p,v_q],E_{k,a}\bigr\rangle_0.
    \]
    Summing over \(a\) gives \(\tfrac14\langle\operatorname{pr}_k[v_j,v_\ell],\operatorname{pr}_k[v_p,v_q]\rangle_0\). Three cases occur.

    \emph{Identical pairs} \((j,\ell)=(p,q)\): the Clifford product is \(-\mathrm{Id}\), so these contribute
    \[
        \frac14\sum_{j<\ell}\bigl\|\operatorname{pr}_k[v_j,v_\ell]\bigr\|_0^2\,\mathrm{Id}=Q_k\,\mathrm{Id}
    \]
    to \(-\sum_a \mathcal{T}_{k,a}^2\).

    \emph{Pairs with one common index}, say \((j,\ell)\) and \((j,q)\) with \(\ell\neq q\): moving \(c(e_j)\) past \(c(e_\ell)\) gives \(c(e_j)c(e_\ell)c(e_j)c(e_q)=c(e_\ell)c(e_q)\), while the reversed order gives \(c(e_j)c(e_q)c(e_j)c(e_\ell)=-c(e_\ell)c(e_q)\). The scalar coefficients are symmetric under exchanging the two pairs, so these terms cancel in the sum.

    \emph{Four distinct indices}, say \(j<\ell<p<q\). Write \(x,y,z,w\) for the projections of \(v_j,v_\ell,v_p,v_q\) to \(\mathfrak{g}_k\). The three disjoint pairings \((xy)(zw)\), \((xz)(yw)\), \((xw)(yz)\) contribute the same Clifford monomial \(c(e_j)c(e_\ell)c(e_p)c(e_q)\) with signs \(+,-,+\) after reordering the four Clifford factors, using zero, one, or two transpositions. Their total coefficient is a multiple of
    \[
        \bigl\langle[x,y],[z,w]\bigr\rangle_0
        -\bigl\langle[x,z],[y,w]\bigr\rangle_0
        +\bigl\langle[x,w],[y,z]\bigr\rangle_0.
    \]
    By ad-invariance, this expression is the pairing of \(x\) and
    \[
        [y,[z,w]]-[z,[y,w]]+[w,[y,z]],
    \]
    which is zero by the Jacobi identity. This proves \eqref{eq:clifford-square}.

    \emph{Step 2: the bound \eqref{eq:bracket-bound}.} Choose \((e_j)_{j=1}^n\) by singular value decomposition of \(\mathrm{d}f\). Then \(v_j=\sigma_j w_j\) with \(\sigma_j\ge 0\) for some \(g_0\)-orthonormal basis \((w_j)_{j=1}^n\) of \(\mathfrak{g}\). Area nonincrease gives \(\sigma_j\sigma_\ell\le 1\) for \(j\neq\ell\), hence
    \[
        Q_k=\frac14\sum_{j<\ell}\sigma_j^2\sigma_\ell^2
        \bigl\|\operatorname{pr}_k[w_j,w_\ell]\bigr\|_0^2
        \le\frac14\sum_{j<\ell}\bigl\|\operatorname{pr}_k[w_j,w_\ell]\bigr\|_0^2.
    \]
    The sum \(\sum_{j<\ell}\|\operatorname{pr}_k[w_j,w_\ell]\|_0^2\) is the squared Hilbert--Schmidt norm of the map
    \[
        \mathcal{B}_k:\Lambda^2\mathfrak{g}\to\mathfrak{g}_k, \qquad X\wedge Y\mapsto \operatorname{pr}_k[X,Y].
    \]
    Thus, it can be computed in a different basis, namely, \((E_{k,a})\) defined in Section~\ref{sec:twisting}. Since \([E_{k,a},E_{k',b}]=0\) when \(k\ne k'\), the Hilbert--Schmidt norm is
    \[
        \|\mathcal{B}_k\|_{\mathrm{HS}}^2=\sum_{a<b}\|[E_{k,a},E_{k,b}]\|_0^2=\frac{1}{2}\sum_{a,b}\|[E_{k,a},E_{k,b}]\|_0^2=\frac{1}{2}\sum_a\|\ad(E_{k,a})\|_{\mathrm{HS}}^2.
    \]
    Here \(\ad X\) is the adjoint endomorphism \(Y\mapsto[X,Y]\). By ad-invariance \eqref{eq:ad-invariance}, the operator \(\ad X\) is skew-adjoint for \(\langle\cdot,\cdot\rangle_0\), so
    \[
        \|\ad X\|_{\mathrm{HS}}^2=-\tr\bigl((\ad X)^2\bigr)=-B_k(X,X).
    \]
    Thus,
    \[
        \|\ad(E_{k,a})\|_{\mathrm{HS}}^2=-B_k(E_{k,a},E_{k,a})=\frac{1}{s_k};
    \]
    summing over \(a\) gives
    \[
        \|\mathcal{B}_k\|_{\mathrm{HS}}^2=\frac{n_k}{2s_k}.
    \]
    Hence,
    \[
        Q_k\le\frac14\|\mathcal{B}_k\|_{\mathrm{HS}}^2=\frac{n_k}{8s_k}=c_k.
    \]
    For the scalar curvature identity, recall that the sectional curvature of a \(g_0\)-orthonormal pair \(u,v\) for a bi-invariant metric is \(\operatorname{sec}(u,v)=\|[u,v]\|_0^2/4\). Hence,
    \begin{align*}
        \Scal_{g_0}&=\sum_{j\neq\ell}\operatorname{sec}(w_j,w_\ell)=\frac{1}{4}\sum_{j\neq\ell}\|[w_j,w_\ell]\|_0^2\\
        &=\frac{1}{2}\sum_k\|\mathcal{B}_k\|_{\mathrm{HS}}^2=\frac14\sum_k\frac{n_k}{s_k}=2\sum_k c_k.
    \end{align*}

    \emph{Step 3: the equality case.} The following analysis is analogous to the rigidity argument in \cite[\S1]{GoetteSemmelmann}. By Step 2, the deficit for each \(k\) is a sum of nonnegative terms,
    \[
        c_k-Q_k=\frac14\sum_{j<\ell}\bigl(1-\sigma_j^2\sigma_\ell^2\bigr)
        \bigl\|\operatorname{pr}_k[w_j,w_\ell]\bigr\|_0^2\ge 0.
    \]
    Equality \(Q_k=c_k\) for every \(k\) forces \(\sigma_j\sigma_\ell=1\) for every pair with \([w_j,w_\ell]\neq 0\).

    Suppose one singular value, say \(\sigma_1\), is greater than one. Then \(\sigma_j\sigma_\ell\le 1\) makes every other singular value strictly less than one, so any pair \(j,\ell\ge 2\) has \(\sigma_j\sigma_\ell<1\); the equality makes \(w_1^\perp=\operatorname{span}(w_2,\dots,w_n)\) an abelian subalgebra. For \(h,h'\in w_1^\perp\), ad-invariance gives
    \[
        \bigl\langle[h,w_1],h'\bigr\rangle_0=\bigl\langle w_1,[h',h]\bigr\rangle_0=0,
        \qquad
        \bigl\langle[h,w_1],w_1\bigr\rangle_0=\bigl\langle h,[w_1,w_1]\bigr\rangle_0=0,
    \]
    so \([h,w_1]\perp w_1^\perp\) and \([h,w_1]\perp w_1\), whence \([h,w_1]=0\). The whole Lie algebra would be abelian, which is impossible in positive dimension by semisimplicity.

    If all singular values are at most one and some \(\sigma_j<1\), then every pair involving \(j\) has product \(<1\), so the equality makes \(w_j\) central; a positive-dimensional semisimple Lie algebra has zero center, again impossible. Hence, all \(\sigma_j=1\) and \(\mathrm{d}f\) is isometric at the point. Conversely, an isometric differential has all \(\sigma_j=1\), and Step 2 gives \(Q_k=c_k\) for every \(k\).
\end{proof}

\subsection{The twisting curvature bound}

We now estimate the twisting curvature endomorphism in the Lichnerowicz formula
\begin{equation}\label{eq:twisting curvature}
    D_L^2=\nabla^*\nabla+\frac{\Scal_{g_L}}{4}\,\mathrm{Id}+\mathcal{R}_L,
    \qquad
    \mathcal{R}_L=\sum_{j<\ell}c(e_j)c(e_\ell)\otimes F^{\mathcal{E}_f}(e_j,e_\ell),
\end{equation}
where the frame runs over an orthonormal basis of \(TZ\), consisting of tangent vectors of \(M\) and the unit torus vectors \(L^{-1}\partial_{t_i}\), and \(F^{\mathcal{E}_f}\) is the curvature of the pulled-back tensor product connection.

\begin{lemma}[Twisting curvature bound]\label{lem:twisting-curvature}
    Suppose \(f\colon M\to G\) is smooth and area-nonincreasing. Let \(D_L\) be the Dirac operator on \((Z,g_L)\) twisted by the pullback \(\mathcal{E}_f\) of the bundle with connection in Lemma~\ref{lem:nonzero-index}. The twisting curvature endomorphism \(\mathcal{R}_L\) in the Lichnerowicz formula~\eqref{eq:twisting curvature} satisfies
    \begin{equation}\label{eq:twisting-bound}
        \mathcal{R}_L\ge-\Bigl(\frac12\sum_k\sqrt{Q_kc_k}+\frac{\kappa}{L}\Bigr)\mathrm{Id}
    \end{equation}
    on \(Z\), for a constant \(\kappa\ge 0\) independent of \(L>0\).
\end{lemma}

\begin{proof}
    \emph{Step 1: the curvature of \(\mathcal{E}_i\).} For the bundle \(\mathcal{E}_i\to G\times S^1\) and the connection \(\nabla^{\mathcal{E}_i}=\mathrm{d}+\eta(t_i)\omega_i\) of Section~\ref{sec:twisting}, the curvature is
    \[
        F_i=\mathrm{d}(\eta\omega_i)+\eta^2\,\omega_i\wedge\omega_i.
    \]
    The pulled-back Maurer--Cartan form satisfies \(\mathrm{d}\omega_i=-\omega_i\wedge\omega_i\), so
    \begin{equation}\label{eq:curvature-Fi}
        F_i=\eta'(t_i)\,\mathrm{d}t_i\wedge\omega_i-\eta(t_i)\bigl(1-\eta(t_i)\bigr)\,\omega_i\wedge\omega_i.
    \end{equation}
    The wedge product here uses matrix multiplication: \((\omega_i\wedge\omega_i)(u,v)=[\omega_i(u),\omega_i(v)]\), and as before, \(t_i\) denotes the coordinate on \(S^1\).

    Evaluating \eqref{eq:curvature-Fi} on \(\mathrm{d}f(e_j),\mathrm{d}f(e_\ell)\), where \(e_j,e_\ell\) are tangent vectors of \(M\), we see that the first term vanishes, since it contains the factor \(\mathrm{d}t_i\), which annihilates vectors tangent to \(M\). Since \(\omega_i(\mathrm{d}f(e_j))=\mathrm{d}\rho_i(v_j)\) and \(\mathrm{d}\rho_i\) is a Lie algebra homomorphism, \eqref{eq:curvature-Fi} becomes
    \[
        -\eta(1-\eta)\,\mathrm{d}\rho_i\bigl([v_j,v_\ell]\bigr)
        =-\frac{b_i}{4}\,\mathrm{d}\rho_i\bigl([v_j,v_\ell]\bigr),
        \quad \text{where }b_i=4\eta(t_i)\bigl(1-\eta(t_i)\bigr)\in[0,1].
    \]
    This identifies the cube parameter of Section~\ref{sec:casimir}.

    \emph{Step 2: the contribution of pairs of tangent vectors of \(M\).} Expanding \([v_j,v_\ell]\) in the bases \((E_{k,a})\) and summing the curvatures for each \(\mathcal{E}_i\), we obtain
    \[
        \mathcal{R}_M=-\frac12\sum_{k,a}\mathcal{T}_{k,a}\otimes A_{k,a}(b).
    \]
    Here \(\mathcal{R}_M\) denotes the part of \(\mathcal{R}_L\) obtained by summing only over pairs of tangent vectors of \(M\):
    \[
        \mathcal{R}_M=\sum_{j<\ell}c(e_j)c(e_\ell)\otimes F^{\mathcal{E}_f}(e_j,e_\ell),
        \qquad e_j,e_\ell\in TM.
    \]
    For a twisted spinor \(\psi\), the operators \(\mathcal{T}_{k,a}\) and \(A_{k,a}\) are skew-adjoint on the spinor and bundle factors, respectively, so each \(\mathcal{T}_{k,a}\otimes A_{k,a}(b)\) is self-adjoint and the pairing with \(\psi\) is real. At fixed \(k\), following the curvature estimate in \cite[\S1]{GoetteSemmelmann}, Cauchy--Schwarz twice bounds the absolute value of the pairing of the sum with \(\psi\):
    \[
        \begin{split}
            \Bigl|\sum_a\bigl\langle(\mathcal{T}_{k,a}\otimes A_{k,a})\psi,\psi\bigr\rangle\Bigr|&
            \le\sum_a\bigl\|(\mathcal{T}_{k,a}\otimes\mathrm{Id})\psi\bigr\|\,
            \bigl\|(\mathrm{Id}\otimes A_{k,a})\psi\bigr\|
            \\
            &\le\Bigl(\sum_a\bigl\|(\mathcal{T}_{k,a}\otimes\mathrm{Id})\psi\bigr\|^2\Bigr)^{1/2}
            \Bigl(\sum_a\bigl\|(\mathrm{Id}\otimes A_{k,a})\psi\bigr\|^2\Bigr)^{1/2}.
        \end{split}
    \]
    By \eqref{eq:clifford-square} the first factor is \(\sqrt{Q_k}\,\|\psi\|\), and by \eqref{eq:casimir-bound} the second is at most \(\sqrt{c_k}\,\|\psi\|\). This gives
    \begin{equation}\label{eq:RM-bound}
        \mathcal{R}_M\ge-\frac12\sum_k\sqrt{Q_kc_k}\,\mathrm{Id}.
    \end{equation}

    \emph{Step 3: pairs with one tangent vector of \(M\) and one of \(T^r\), and pairs of tangent vectors of \(T^r\).} For a mixed pair, with one vector \(L^{-1}\partial_{t_i}\) and the other \(\mathrm{d}f(e_j)\), evaluate \eqref{eq:curvature-Fi}:
    \[
        F_i(L^{-1}\partial_{t_i},\mathrm{d}f(e_j))=L^{-1}\eta'(t_i)\,\mathrm{d}\rho_i(v_j).
    \]
    Let \(\mathcal{R}_{\mathrm{mix}}\) denote the contribution of these mixed pairs to \(\mathcal{R}_L\). Then
    \[
        \|\mathcal{R}_{\mathrm{mix}}\|_{\mathrm{op}}\le \frac{1}{L}\sum_{i=1}^r\sum_{j=1}^n|\eta'(t_i)|\,\|\mathrm{d}\rho_i(v_j)\|_{\mathrm{op}}.
    \]
    Since \(\eta'\) is fixed, \(M\) is compact and \(f\) smooth, the right-hand side is bounded by \(\kappa/L\), where \(\kappa\) is independent of \(L\). Lastly, for pairs of torus vectors, the contribution is zero. Combining these estimates with \eqref{eq:RM-bound} gives \eqref{eq:twisting-bound}.
\end{proof}

\begin{remark}
    The two lemmas combine as follows. Under the scalar curvature hypothesis \(\Scal_g\ge\Scal_{g_0}\circ f\) and the identity \eqref{eq:scalar-identity}, the arithmetic--geometric mean inequality \(\sqrt{Q_kc_k}\le\tfrac12(Q_k+c_k)\) gives
    \begin{equation}\label{eq:potential}
        q:=\frac{\Scal_g}{4}-\frac12\sum_k\sqrt{Q_kc_k}
        \ge\frac12\sum_k c_k-\frac14\sum_k(Q_k+c_k)
        =\frac14\sum_k(c_k-Q_k)\ge 0,
    \end{equation}
    with \(q>0\) at any point where \(\mathrm{d}f\) fails to be isometric, by the equality case of Lemma~\ref{lem:bracket}. The potential \(q\) is the input to the uniform lower bound in Section~\ref{sec:lower-bound} and to the final contradiction in Section~\ref{sec:proof}.
\end{remark}

\section{A uniform lower bound on the product}\label{sec:lower-bound}

In this section we prove that a nonnegative potential that is positive somewhere forces a uniform lower bound for the twisted Dirac operator on \(M\times T^r\), with an error that vanishes as the torus grows. The proof combines the first eigenvalue of a Schr\"odinger operator on \(M\) with Kato's inequality applied slice by slice.

\subsection{A uniform lower bound}

Let \(q\ge0\) be continuous on the closed connected manifold \(M\), with \(q\not\equiv0\). We use the convention \(\Delta=\operatorname{div}_g\operatorname{grad}_g\). By standard spectral theory, \(-\Delta+q\) has a positive first eigenvalue
\begin{equation}\label{eq:rayleigh}
    \nu=\inf_{0\neq u\in H^1(M)}
    \frac{\displaystyle\int_M\bigl(|\mathrm{d}u|^2+q|u|^2\bigr)}{\displaystyle\int_M|u|^2}.
\end{equation}
The positivity follows because a minimizer with \(\nu=0\) would be constant and would vanish on the open set \(\{q>0\}\). We shall also use Kato's inequality \cite{Kato}
\[
    \bigl|\nabla|\psi|\bigr|\le|\nabla\psi|
\]
for smooth sections of a Hermitian bundle.

On the product \((Z,g_L)=(M\times T^r,\,g\oplus L^2\sum_i \mathrm{d}t_i^2)\), the torus factor is flat, so
\[
    \Scal_{g_L}=\Scal_g\circ\operatorname{pr}_M;
\]
the product metric adds no scalar curvature. The volume element factorizes as \(\mathrm{d}\mathrm{vol}_{g_L}=L^r\,\mathrm{d}\mathrm{vol}_g\,\mathrm{d}t\), and for each fixed \(t\in T^r\) the slice \(M\times\{t\}\) carries the metric \(g\) and the restricted Hermitian connection. Writing \(\nabla_M\) for the covariant derivatives along tangent vectors of \(M\) only, the integrated Lichnerowicz formula is
\begin{equation}\label{eq:Lich estimate}
    \begin{split}
        \|D_L\psi\|_{L^2}^2
        &=\int_Z\Bigl(|\nabla\psi|^2+\frac{\Scal_{g_L}}{4}|\psi|^2
        +\langle\mathcal{R}_L\psi,\psi\rangle\Bigr)\,\mathrm{d}\mathrm{vol}_{g_L}\\
        &\ge \int_Z\Bigl(|\nabla_M\psi|^2+\frac{\Scal_{g_L}}{4}|\psi|^2
        +\langle\mathcal{R}_L\psi,\psi\rangle\Bigr)\,\mathrm{d}\mathrm{vol}_{g_L}.
    \end{split}
\end{equation}
On each slice, Kato's inequality gives
\[
    \bigl|\nabla_M|\psi|\bigr|\le |\nabla_M\psi|
    \qquad\text{almost everywhere.}
\]

\begin{lemma}[Uniform lower bound for the twisted Dirac operator]\label{lem:lower-bound}
    Let \(q\ge 0\) be continuous on \(M\) with \(q\not\equiv 0\). For every \(L>0\) let \(D_L\) be a twisted Dirac operator on the spin product \((Z,g_L)\) with a Hermitian twisting connection and twisting curvature endomorphism \(\mathcal{R}_L\). If
    \begin{equation}\label{eq:lower-bound-hypothesis}
        \frac{\Scal_g}{4}\,\mathrm{Id}+\mathcal{R}_L\ge(q-\kappa/L)\,\mathrm{Id}
    \end{equation}
    for a constant \(\kappa\ge 0\) independent of \(L\), there is a constant \(\nu>0\) independent of \(L\) such that
    \begin{equation}\label{eq:lower-bound}
        \|D_L\psi\|_{L^2(Z,g_L)}^2\ge(\nu-\kappa/L)\,\|\psi\|_{L^2(Z,g_L)}^2
    \end{equation}
    for every smooth twisted spinor \(\psi\).
\end{lemma}

\begin{proof}
    Let \(\nu>0\) be the first eigenvalue of \(-\Delta+q\) on \(M\). In the integrated twisted Lichnerowicz formula, retain only the squared covariant derivatives along tangent vectors of \(M\). By \eqref{eq:Lich estimate} and \eqref{eq:lower-bound-hypothesis},
    \[
        \|D_L\psi\|_{L^2(Z,g_L)}^2
        \ge\int_Z\Bigl(|\nabla_M\psi|^2+(q-\kappa/L)|\psi|^2\Bigr)\,\mathrm{d}\mathrm{vol}_{g_L}.
    \]
    On each slice \(M\times\{t\}\) the restricted connection is Hermitian, so Kato's inequality gives \(|\nabla_M|\psi||\le|\nabla_M\psi|\) almost everywhere. Apply \eqref{eq:rayleigh} to \(|\psi(\cdot,t)|\) in \(H^1(M)\):
    \[
        \int_M\Bigl(\bigl|\nabla_M|\psi|\bigr|^2+q|\psi|^2\Bigr)\,\mathrm{d}\mathrm{vol}_g
        \ge\nu\int_M|\psi|^2\,\mathrm{d}\mathrm{vol}_g.
    \]
    Integrating in \(t\) with the scaled torus volume \(L^r\,\mathrm{d}t\), the factor \(L^r\) multiplies both sides equally, and \eqref{eq:lower-bound} follows.
\end{proof}

\begin{remark}
    For \(L>\kappa/\nu\) the right-hand side of \eqref{eq:lower-bound} is strictly positive for \(\psi\neq 0\), so \(D_L\) has no kernel. Since \(D_L\) is self-adjoint and exchanges chiralities, \(\ker D_L^+=\ker D_L\cap\Gamma(S^+\otimes \mathcal{E}_f)=0\) and likewise \(\ker D_L^-=0\), whence \(\ind D_L^+=0\).
\end{remark}

\section{Proof of the rigidity theorem}\label{sec:proof}

In this section we combine the preceding results and reduce the general case to the simply connected one.

\subsection{Covering reduction}

For a compact connected semisimple \(G\), the universal cover \(p\colon\tilde G\to G\) is compact and finite, with \(\deg p=|\pi_1(G)|\) \cite{FreudenthalDeVries}. Pull back \(g_0\) and the orientation; then \(p\) is an orientation-preserving local isometry. Given \(f\colon M\to G\), form the pullback covering
\[
    \begin{tikzcd}
        \hat M \rar{\tilde{f}} \dar{\pi} & \tilde G \dar{p} \\
        M \rar {f} &  G
    \end{tikzcd}
\]
For a connected component \(M'\) of \(\hat M\), the projection \(\pi\colon M'\to M\) is a finite covering of degree \(d>0\). Give \(M'\) the pulled-back metric, spin structure, and orientation. The degrees multiply:
\[
    (\deg p)\,\deg\tilde f=\deg(p\circ\tilde f)=\deg(f\circ\pi)=d\,\deg f\neq 0,
\]
so \(\deg\tilde f\neq 0\). The hypotheses \eqref{eq:hypotheses} are pointwise and are preserved by local isometries, so they lift to \(\tilde f\). If \(\tilde f\) is a local isometry, then so is \(f\). Hence it suffices to prove the theorem when \(G\) is simply connected.

\subsection{Proof of Theorem~\ref{thm:main} and Corollary~\ref{cor:area-rigid}}

\begin{proof}[Proof of Theorem~\ref{thm:main}]
    For \(n=0\), \(G\) and \(M\) are points and \(f\) is an isometry. Assume \(G\) is simply connected and positive-dimensional. Take \(D_L\) from Lemma~\ref{lem:nonzero-index}. By Lemma~\ref{lem:twisting-curvature}, the hypothesis \eqref{eq:lower-bound-hypothesis} of Lemma~\ref{lem:lower-bound} holds with the potential \(q\) of \eqref{eq:potential} and the constant \(\kappa\). By Lemma~\ref{lem:bracket} and the remark at the end of Section~\ref{sec:bracket}, \(q\ge0\), and
    \[
        q\equiv0\iff \Scal_g\equiv\Scal_{g_0}\circ f \text{ and } f \text{ is a local isometry}.
    \]
    If \(q\not\equiv0\), Lemma~\ref{lem:lower-bound} gives \(\ker D_L=0\) for \(L>\kappa/\nu\), contradicting the nonzero index \eqref{eq:index}. Hence \(q\equiv0\), and \(f\) is a local isometry.

    Since \(G\) is simply connected, this local isometry is an isometry: its image is open by local invertibility and closed by compactness of \(M\), hence all of \(G\); it is a proper surjective local isometry, hence a covering map, and simple connectivity gives one sheet.

    The covering reduction above then gives a local isometry for a general \(G\), completing the proof.
\end{proof}

\begin{proof}[Proof of Corollary~\ref{cor:area-rigid}]
    The Lie group is spin. The dominance on \(\Lambda^2TG\) makes \(\mathrm{id}\colon(G,g)\to(G,g_0)\) area-nonincreasing, and Theorem~\ref{thm:main} makes it a local isometry, with \(\deg(\mathrm{id})=1\). Hence \(g=g_0\).
\end{proof}

\bibliographystyle{plainurl}
\bibliography{scalarrigid}

\begin{thebibliography}{10}

\bibitem{AtiyahHirzebruch}
M.~F. Atiyah and F.~Hirzebruch.
\newblock Vector bundles and homogeneous spaces.
\newblock In {\em Differential geometry}, volume~3 of {\em Proceedings of
  Symposia in Pure Mathematics}, pages 7--38. American Mathematical Society,
  Providence, R.I., 1961.
\newblock \href {https://doi.org/10.1090/pspum/003/0139181}
  {\path{doi:10.1090/pspum/003/0139181}}.

\bibitem{AtiyahSinger}
M.~F. Atiyah and I.~M. Singer.
\newblock The index of elliptic operators. {III}.
\newblock {\em Ann. of Math. (2)}, 87:546--604, 1968.
\newblock \href {https://doi.org/10.2307/1970717} {\path{doi:10.2307/1970717}}.

\bibitem{BarZiemke}
Christian B{\"a}r and Remo Ziemke.
\newblock Spectral flow and the {A}tiyah-{P}atodi-{S}inger index theorem, 2025.
\newblock \href {https://arxiv.org/abs/2512.04968} {\path{arXiv:2512.04968}}.

\bibitem{FreudenthalDeVries}
Hans Freudenthal and H.~de~Vries.
\newblock {\em Linear {L}ie groups}, volume~35 of {\em Pure and Applied
  Mathematics}.
\newblock Academic Press, New York-London, 1969.

\bibitem{GoetteSemmelmann}
S.~Goette and U.~Semmelmann.
\newblock Scalar curvature estimates for compact symmetric spaces.
\newblock {\em Differential Geom. Appl.}, 16(1):65--78, 2002.
\newblock \href {https://doi.org/10.1016/S0926-2245(01)00068-7}
  {\path{doi:10.1016/S0926-2245(01)00068-7}}.

\bibitem{Goette}
Sebastian Goette.
\newblock Scalar curvature estimates by parallel alternating torsion.
\newblock {\em Transactions of the American Mathematical Society},
  363(01):165--183, January 2011.
\newblock \href {https://doi.org/10.1090/S0002-9947-2010-04878-0}
  {\path{doi:10.1090/S0002-9947-2010-04878-0}}.

\bibitem{Gromov101}
Misha Gromov.
\newblock 101 questions, problems and conjectures around scalar curvature.
\newblock
  \url{https://www.ihes.fr/~gromov/wp-content/uploads/2018/08/101-problemsOct1-2017},
  2017 lecture notes.

\bibitem{GromovFourLectures}
Misha Gromov.
\newblock Four lectures on scalar curvature, 2019.
\newblock \href {https://arxiv.org/abs/1908.10612v1}
  {\path{arXiv:1908.10612v1}}.

\bibitem{Hodgkin}
Luke Hodgkin.
\newblock On the {$K$}-theory of {L}ie groups.
\newblock {\em Topology}, 6:1--36, 1967.
\newblock \href {https://doi.org/10.1016/0040-9383(67)90010-9}
  {\path{doi:10.1016/0040-9383(67)90010-9}}.

\bibitem{Kato}
Tosio Kato.
\newblock Schr\"odinger operators with singular potentials.
\newblock {\em Israel J. Math.}, 13:135--148, 1972.
\newblock \href {https://doi.org/10.1007/BF02760233}
  {\path{doi:10.1007/BF02760233}}.

\bibitem{LawsonMichelsohn}
H.~Blaine Lawson, Jr. and Marie-Louise Michelsohn.
\newblock {\em Spin geometry}, volume~38 of {\em Princeton Mathematical
  Series}.
\newblock Princeton University Press, Princeton, NJ, 1989.

\bibitem{LiSuWang}
Yihan Li, Guangxiang Su, and Xiangsheng Wang.
\newblock Spectral flow, {L}larull's rigidity theorem in odd dimensions and its
  generalization.
\newblock {\em Sci. China Math.}, 67(5):1103--1114, 2024.
\newblock \href {https://doi.org/10.1007/s11425-023-2138-5}
  {\path{doi:10.1007/s11425-023-2138-5}}.

\bibitem{Llarull}
Marcelo Llarull.
\newblock Sharp estimates and the {D}irac operator.
\newblock {\em Math. Ann.}, 310(1):55--71, 1998.
\newblock \href {https://doi.org/10.1007/s002080050136}
  {\path{doi:10.1007/s002080050136}}.

\bibitem{LockmanZeidler}
Samuel Lockman and Rudolf Zeidler.
\newblock Scalar curvature rigidity for products of convex hypersurfaces, 2026.
\newblock \href {https://arxiv.org/abs/2606.15710} {\path{arXiv:2606.15710}}.

\bibitem{SunDai}
Yukai Sun and Xianzhe Dai.
\newblock Gromov rigidity of bi-invariant metrics on {L}ie groups and
  homogeneous spaces.
\newblock {\em SIGMA Symmetry Integrability Geom. Methods Appl.}, 16:Paper No.
  068, 6, 2020.
\newblock \href {https://doi.org/10.3842/SIGMA.2020.068}
  {\path{doi:10.3842/SIGMA.2020.068}}.

\end{thebibliography}

\end{document}